\documentclass[10pt,a4paper,reqno]{amsart}
\usepackage[hmargin=1.35in,vmargin=0.9in]{geometry}
\usepackage{amsmath,amssymb,amsthm,mathtools}
\usepackage{microtype}
\usepackage[hidelinks]{hyperref}

\newtheorem{theorem}{Theorem}[section]

\newtheorem{lemma}[theorem]{Lemma}
\numberwithin{equation}{section}

\newcommand{\D}{\mathcal D}
\newcommand{\M}{\mathcal M}
\newcommand{\Sc}{\mathcal S}
\newcommand{\T}{\mathbb T}
\newcommand{\DD}{\mathbb D}
\newcommand{\dist}{\operatorname{dist}}
\renewcommand{\Cap}{\operatorname{Cap}}

\title{Three remarks on cyclicity in the Dirichlet space}
\author{Adem Limani}
\address{Centre for Mathematical Sciences, Lund University, Sweden}
\email{adem.limani@math.lu.se}
\date{}

\usepackage{etoolbox}
\makeatletter
\patchcmd{\@maketitle}{\global\topskip42\p@}{\global\topskip30\p@}{}{}
\patchcmd{\@maketitle}{\dimen@34\p@}{\dimen@22\p@}{}{}
\patchcmd{\@setauthors}{\@topsep30\p@}{\@topsep22\p@}{}{}
\patchcmd{\@setabstracta}{\skip@20\p@}{\skip@14\p@}{}{}
\renewcommand\paragraph{\@startsection{paragraph}{4}{\z@}{.5\linespacing\@plus.5\linespacing}{-.5em}{\normalfont\scshape}}
\g@addto@macro\normalsize{\setlength\abovedisplayskip{6pt plus 2pt minus 3pt}\setlength\belowdisplayskip{6pt plus 2pt minus 3pt}}
\makeatother
\begin{document}
\begin{abstract}
The problem of characterizing the cyclic functions in the Dirichlet space of analytic functions in the unit-disk $\DD$ is revisited. In this note, we recast the cyclicity problem in terms of energy, porosity and singular capacity. While most of these reformulations are metric, at least one is more geometric.
\end{abstract}
\maketitle

\section{Introduction}

\paragraph{Background.}

Let $\D$ denote the Dirichlet space of analytic functions $f$ on the unit-disk
$\DD$ with
\[
 \|f\|_{\D}^2=\|f\|_{H^2}^2+\D(f)<\infty,\qquad
 \D(f)=\int_{\DD}|f'|^2\,dA,
\]
where $dA$ is the unit-normalized area measure on $\DD$. A function $f\in\D$
is \emph{cyclic} if its polynomial multiples are dense in $\D$. Since polynomials are dense in $\D$, this amounts to
\[
\dist\left( 1, [f] \right) = \inf_p\|1-pf\|_{\D}=0,
\]
where $p$ ranges over all polynomials, and $[f]$ denotes the smallest closed $M_z$-invariant subspace containing $f$.

Brown and Shields \cite{BS} showed that a cyclic function $f\in \D$ must be outer (since $\D \hookrightarrow H^2$ and Beurling's Theorem kicks in!), and in addition, its boundary zero set on the unit circle $\T$
\[
Z(f) := \{\zeta \in \T: \lim_{r \to 1-} f(r\zeta) = 0 \}
\]
must have logarithmic capacity zero. They conjectured that
these two conditions are also sufficient, which remained open for several decades, until Chen, Fang
and Guo \cite{CFG} recently exhibited a counterexample. Shortly after, Malman \cite{Ma} substantially strengthened their result, by showing that the counterexamples persist even among H\"older continuous functions vanishing on Beurling--Carleson sets.

As the conjecture fails, it is natural to wonder what the ``right'' characterization of cyclicity in $\D$ is, or whether a ``natural'' one even exists. In this brief note, we recast the problem in three different ways, each capturing a different aspect of it. Much like the suggested characterization of Brown and Shields, the ones presented here are also capacity notions of metric nature.

\paragraph{Acknowledgements and declaration.} I appreciate discussions with Alexandru Aleman, Erik Avelin and Bartosz Malman, and I am especially grateful to Michael Hartz for generously sharing his notes. AI assistance was used in generating the ideas presented here, hence my own contribution is purely expository.

\paragraph{Notation.}
To fix some notation, we let $dm$ denote the normalized arc-length measure on the unit circle $\T$.
The notation $X\lesssim Y$ means $X\le CY$ for a constant $C$ independent of
the parameters involved, and we write
$X\asymp Y$ whenever $X\lesssim Y\lesssim X$. Occasionally, we write $X\lesssim_M Y$ to indicate that the constant $C$ depends on a parameter $M>0$.

\subsection{Energy conditions}

\paragraph{General Dirichlet functions.}
The first condition to be presented is an energy condition of a sort. Given an integrable function $\psi>0$ on $\T$, we consider the quantity
\begin{equation}\label{energy}
 \mathcal E(\psi)=\int_\T\int_\T\frac{\Phi(\psi(\zeta),\psi(\xi))}{|\zeta-\xi|^2}\,dm(\zeta)\,dm(\xi),
 \qquad\Phi(x,y)=(x^2-y^2)\log \frac{x}{y} .
\end{equation}
The reader may notice that whenever $\log \psi \in L^1(\T,dm)$, the quantity $\mathcal E (\psi)$ is just Carleson's formula for the outer function $F$ with $|F|=\psi$ on $\T$, that is,
\begin{equation}\label{outer}
 \D(F)=\mathcal E(\psi),
\end{equation}
see \cite[Theorem~2.2]{EKR}. Given $f \in \D$, we define
\[
 \Gamma(f)=\inf\Bigl\{\frac{\mathcal E(\psi)}{\|\psi\|_{L^2(m)}^2}:\
 0<\psi\lesssim|f|\ \ m\text{-a.e.\ on }\T\Bigr\},
\]
where the implicit constant in $\lesssim$ may possibly depend on $\psi$. The quantity $\Gamma(f)$ measures the energy relative to the mass, among positive functions not exceeding the size of $f$. The first observation goes as follows.

\begin{theorem}\label{gamma}
Let $f\in\D$ be outer. Then the following Szeg\H{o}-distance formula holds
\begin{equation}\label{szego}
 \dist_{\D}(1,[f])^2=1-\sup\Bigl\{\frac{\exp\bigl(2\int_\T\log\psi\,dm\bigr)}{\|\psi\|_{L^2(m)}^2+\mathcal E(\psi)}:\ 0<\psi\lesssim|f|\ \ m\text{-a.e.\ on }\T\Bigr\}.
\end{equation}
As a consequence
\[
\frac{\Gamma(f)}{1+\Gamma(f)}\leq \dist_{\D}(1,[f])^2\leq \frac{2\,\Gamma(f)}{1+\Gamma(f)} ,
\]
and thus $f$ is cyclic in $\D$ if and only if $\Gamma(f)=0$.
\end{theorem}

As in Szeg\H{o}'s theorem, the geometric mean $\exp\int_\T\log\psi\,dm$ enters as the value at the origin of the outer function with modulus $\psi$, while the energy $\mathcal E(\psi)$ accounts for its Dirichlet integral.

The reader may object that the quantity $\Gamma(f)$ (for outer function) is not a condition on the zero set $Z(f)$ alone, hence is not very satisfactory. However, we remind the reader that a condition on the zero sets alone has already been ruled out.

\begin{quote}
\emph{There exist two outer functions $f,g\in\D\cap C(\T)$ with the same zero set of logarithmic capacity zero, such that $g$ is cyclic in $\D$, while $f$ is not.}
\end{quote}

Indeed, it was observed by Hartz \cite[Theorem~1]{Ha}, and independently by Malman in \cite{Ma}, that there exist outer functions with smooth extensions up to $\T$, which are not cyclic,
despite their boundary zero sets having zero logarithmic capacity. On the other hand, Brown and Cohn \cite{BC} showed that for every compact set $E\subset \T$ of logarithmic capacity zero, there exists a cyclic
function in $\D\cap C(\T)$ which vanishes precisely on $E$.

\paragraph{Smooth Dirichlet functions.} We now restrict our attention to functions $f\in \D$ which extend to H\"older continuous functions on $\T$, that is, satisfy
\[
\sup_{\zeta, \xi \in \T} \frac{\lvert f(\zeta)-f(\xi) \rvert}{|\zeta-\xi|^{\alpha}} < \infty, \qquad \text{for some} \quad 0<\alpha\leq 1.
\]
For a compact set $E\subset\T$, we let
\[
\delta_E(\zeta):=\dist(\zeta,E), \qquad \zeta \in \T,
\]
denote the normalized arc-length distance from $\zeta$ to $E$. Recall that $\delta_E$ is a non-negative Lipschitz continuous function on $\T$ which vanishes precisely at $E$. Similar to the definition of $\Gamma(f)$, we now define
\[
\gamma(E) := \inf \Bigl\{ \frac{\mathcal{E}(\psi)}{ \| \psi \|_{L^2(m)}^2}: 0<\psi \lesssim \delta_E \ \ m\text{-a.e.\ on }\T \Bigr\}.
\]
It is not difficult to verify, as in Lemma~\ref{LEM:LOGPSI}, that $E$ has finite Beurling--Carleson entropy, that is, $\log \delta_E \in  L^1(\T,dm)$, if and only if $\mathcal{E}(\delta_E)<\infty$. In that case, we can define an outer function $F_E$ with $|F_E(\zeta)|= \delta_E$ on $\T$, and thus retrieve the relation
\[
\gamma(E)= \Gamma(F_E).
\]
The next observation provides an energy characterization of cyclicity in $\D$ among the subclass of smooth functions. This time, the condition depends on the zero set alone.

\begin{theorem}\label{set}
Let $f\in\D$ be outer and Hölder continuous on the closed disk $\overline{\mathbb{D}}$, with zero set
$E$ on $\T$. Then $f$ is cyclic if and only if $\gamma(E)=0$.
\end{theorem}

Technically, the proof only needs that $f\in C(\T) \cap \D$ and satisfies
$|f(\zeta)|\lesssim\dist(\zeta,E)^\alpha$ for all $\zeta\in\T$ and some $\alpha>0$, but in view of the discussion following Theorem~\ref{gamma}, some additional smoothness condition on $f$ is also strictly necessary.

\subsection{Porous zero sets}
It was further conceivable that a continuous function $f\in\D$, vanishing only on a set $E$ of finite Beurling--Carleson entropy, is cyclic if and only if $E$ has zero logarithmic capacity. Malman \cite{Ma} disproved this in a strong sense, by exhibiting a single such set $E$ of logarithmic capacity zero, for which every H\"older continuous $f\in\D$ vanishing on $E$ is non-cyclic.

This may suggest dropping the hope for a geometric characterization in terms of zero sets, even among smooth functions. However, replacing the Beurling--Carleson condition by a variant that holds at every scale, we retrieve a positive result. A compact set $E\subset\T$ is \emph{porous} if there is $c=c(E)>0$, such that
for every arc $I\subset\T$
\begin{equation}\label{EQ:POROUS}
\frac1{|I|}\int_I\log\frac1{\dist(\zeta,E)}\,dm(\zeta)\leq
 \log\frac1{|I|}+c.
\end{equation}
This is equivalent to the more geometric condition that there exists $c'=c'(E)>0$, such that for every arc $I\subset\T$ there is a subarc $J\subset I\setminus E$ with $|J|\geq c'|I|$, see \cite{Dy,Br}. That is, a fixed portion of any arc misses $E$. Moreover, Dyn'kin \cite{Dy} showed that these are precisely the sets on which every Hölder continuous function on $\T$ can be interpolated by an analytic function with the same property, see also Bruna \cite{Br} for higher order derivatives. For such sets we can answer the more general question of Brown and Shields, see \cite[Problem~9.3.1]{Primer}.

\begin{theorem}\label{porous}
Let $f\in C(\T)\cap\D$ be outer and suppose that its zero set $E$ on $\T$ is porous. Then
\[
 [f]=\D_E:=\{g\in\D:g=0\text{ on }E\}.
\]
In particular, $f$ is cyclic if and only if $E$ has zero logarithmic capacity.
\end{theorem}

Here we recall that the radial boundary values of a function in $\D$ exist outside a set of logarithmic capacity zero, see \cite[Chapter~3]{Primer}, and the condition $g=0$ on $E$ is understood in this sense. Porosity enters the proof through a theorem of Dyn'kin and Bruna, which provides an outer function comparable to $\dist(z,E)^{1/2}$ throughout the disk. For general Beurling--Carleson sets there is no such function, and Malman's counterexample shows that this is not a mere technicality. With a bit more work, the argument also covers countable unions of porous sets, at least when it comes to cyclicity of H\"older continuous functions. We do not pursue this here, as we prefer to keep the statement simple. For recent work in a similar spirit, see \cite{EKM}. The proof of Theorem~\ref{porous} involves solving a simple $\bar\partial$-problem (please don't panic!).

\subsection{Evaporating singular mass}

At last, we include a reformulation which arose from the counterexample of Chen, Fang and Guo \cite{CFG}. For a finite positive singular measure $\mu$ on $\T$, let
\[
 S_\mu(z)=\exp\Bigl(-\int_\T\frac{\xi+z}{\xi-z}\,d\mu(\xi)\Bigr)
 \qquad\text{and}\qquad
 \M_\mu=S_\mu H^2\cap\D .
\]
The counterexample in \cite{CFG} rests on the observation that there exist outer functions that can be approximated by functions in $\M_{\mu_n}$, where the measures $\mu_n$ are supported on sets of logarithmic capacity zero and their masses evaporate as $n\to \infty$, while the distance from $1$ to
$\M_{\mu_n}$ is preserved. This led Hartz \cite{Ha} to introduce the following
notion of capacity of a compact set $E\subset\T$, called the \emph{singular
capacity},
\[
 \Sc(E)=\inf_{\varepsilon>0}\,\sup\bigl\{\dist_{\D}(1,\M_\mu):\
 \operatorname{supp}\mu\subset E,\ \mu(\T)\le\varepsilon\bigr\}.
\]
Hartz observed that $\Sc(E)$ bounds $\dist_{\D}(1,[f])$ from below whenever $f$ is smooth and vanishes on $E$ \cite[Proposition~7]{Ha}, and mentioned that equality holds, with a rather technical proof. We present a fairly simple proof.

\begin{theorem}[Hartz]\label{distance}
Let $f\in\D$ be outer and Hölder continuous on the closed disk, with zero set
$E$ on $\T$. Then $\dist_{\D}(1,[f])=\Sc(E)$.
\end{theorem}

Despite the fact that the notion of singular capacity is far from geometric (nor easy to check), it underlines that the obstruction to cyclicity found in \cite{CFG} is not ``ad hoc'', but intrinsic to the problem.

\section{The proofs}

\subsection{Energy conditions}\label{SEC:ENERGY}
Before turning to the proof of Theorem~\ref{gamma}, we shall make the following simple, but central observation.

\begin{lemma}\label{LEM:LOGPSI} Whenever $\psi>0$ is a function in $L^2(\T,dm)$ satisfying $\mathcal{E}(\psi)<\infty$, then $\log\psi\in L^1(\T,dm)$, and hence the outer function $F$ with $|F|=\psi$ on $\T$ belongs to $\D$.
\end{lemma}
\begin{proof}
Fix $\varepsilon>0$ small enough so that $m(\{\psi\ge\varepsilon\})>0$, and note that
\[
\Phi(\psi(\zeta),\psi(\xi))\ge\frac34\varepsilon^2\log(\varepsilon/\psi(\xi)), \qquad \text{if} \quad \psi(\zeta)\ge\varepsilon, \quad \psi(\xi)\le\varepsilon/2 .
\]
Integrating yields $\int_{\{\psi\le\varepsilon/2\}}\log(\varepsilon/\psi)\,dm\lesssim_\psi\mathcal E(\psi)$, which, together with $\log^+\psi\le\psi$, is enough to conclude that $\log \psi \in L^1(\T,dm)$. The rest follows from \eqref{outer}.
\end{proof}

\begin{proof}[Proof of Theorem~\ref{gamma}]
Since $\langle h,1\rangle_{\D}=h(0)$, expanding the norm shows that for any non-zero $h\in\D$
\[
\inf_{c\in\mathbb{C}}\|1-ch\|_{\D}^2=1-\frac{|h(0)|^2}{\|h\|_{\D}^2} .
\]
For the lower bounds, pick a polynomial $p$ and set $\psi:=|pf|$, which satisfies $\psi\leq\|p\|_{L^\infty(\T)}|f|$ on $\T$. If $F$ denotes the outer factor of $pf$, then the fact that multiplication by inner factors is expansive (cf.\ \cite[Theorem~2.1]{EKR}) and \eqref{outer} give $\|pf\|_{\D}^2\geq\|F\|_{\D}^2=\|\psi\|_{L^2(m)}^2+\mathcal E(\psi)$. Since also $|pf(0)|\leq|F(0)|=\exp\int_\T\log\psi\,dm\leq\|\psi\|_{L^2(m)}$ by Jensen's inequality, we obtain
\[
\|1-pf\|_{\D}^2\geq1-\frac{\exp\bigl(2\int_\T\log\psi\,dm\bigr)}{\|\psi\|_{L^2(m)}^2+\mathcal E(\psi)}\geq\frac{\mathcal E(\psi)}{\|\psi\|_{L^2(m)}^2+\mathcal E(\psi)}\geq\frac{\Gamma(f)}{1+\Gamma(f)} .
\]
Taking the infimum over $p$ gives the lower bounds.

Conversely, pick a function $0<\psi\lesssim|f|$ with $\mathcal E(\psi)<\infty$, and let $F\in\D$ be the outer function with $|F|=\psi$ on $\T$, see Lemma~\ref{LEM:LOGPSI}. Since $f$ and $F$ are outer and $|F|\lesssim|f|$ on $\T$, we have $F/f\in H^\infty(\DD)$, hence the domination principle of Richter and Sundberg \cite{RS91} implies that $F\in[f]$. Moreover, since $F-F(0)$ vanishes at the origin, we have $\|F-F(0)\|_{H^2}^2\leq\D(F)=\mathcal E(\psi)$, and thus $\exp(2\int_\T\log\psi\,dm)=|F(0)|^2=\|\psi\|_{L^2(m)}^2-\|F-F(0)\|_{H^2}^2\geq\|\psi\|_{L^2(m)}^2-\mathcal E(\psi)$. Hence
\[
\dist_{\D}(1,[f])^2\leq1-\frac{\exp\bigl(2\int_\T\log\psi\,dm\bigr)}{\|\psi\|_{L^2(m)}^2+\mathcal E(\psi)}\leq\frac{2\,\mathcal E(\psi)}{\|\psi\|_{L^2(m)}^2+\mathcal E(\psi)} ,
\]
and taking the infimum over $\psi$ gives the upper bounds.
\end{proof}

\begin{proof}[Proof of Theorem~\ref{set}]
Since $f$ is assumed to be H\"older continuous on $\overline{\DD}$ and vanishes only on $E$, we have that 
\begin{equation}\label{holder}
\lvert f(\zeta) \rvert \leq C \dist(\zeta, E)^{\alpha}, \qquad \zeta \in \T ,
\end{equation}
for some $0<\alpha\leq 1$. Since $\log|f|$ is integrable, so is $\log\delta_E$, hence $E$ has finite Beurling--Carleson entropy, and the outer function $F_E$ with $|F_E|=\delta_E$ on $\T$ belongs to $\D$ by \eqref{outer}. As $\Gamma(F_E)=\gamma(E)$, according to
Theorem~\ref{gamma} the proof follows once we establish that
\[
[F_E]=[f].
\]
For one inclusion, pick an integer $k\ge1/\alpha$, and note that since $f$ is bounded, \eqref{holder} gives $|f^k|\lesssim|F_E|$ on $\T$. Now since $f^k$ and $F_E$ are outer, this estimate remains true in $\DD$,
\[
 |f(z)|^k\lesssim|F_E(z)|,\qquad z\in\DD,
\]
hence invoking the domination principle of Richter and Sundberg \cite{RS91}, we get that
$f^k\in[F_E]$. But since $[f^k]=[f]$ by a theorem of Richter and Sundberg \cite[Theorem~4.3]{RS92}, we conclude that $[f]\subseteq[F_E]$. The converse containment requires a bit more effort, but follows from
the work of El-Fallah, Kellay and Ransford \cite[Theorem~3.1]{EKR}, which asserts
that every $g\in\D$ with $|g(\zeta)|\lesssim \delta_E(\zeta)$ on $\T$ belongs to
$[f]$. This completes the proof.
\end{proof}

\subsection{Cyclicity among porous zero sets}\label{SEC:POROUS}

Here we establish Theorem~\ref{porous}, thereby identifying $[f]$ whenever its zero set is porous. To this end, we shall recall two basic facts
about porous sets.

\paragraph{Dyn'kin's outer function.}

The first fact is a theorem of Dyn'kin \cite{Dy} (see also Bruna \cite{Br}), which asserts that for any porous set $E \subset \T$, there exists an outer function $G_E$, such that
\begin{equation}\label{dynkin}
 \textbf{(i)} \quad |G_E(z)|\asymp\dist(z,E)^{1/2},\qquad \textbf{(ii)} \quad |G_E'(z)|\lesssim\dist(z,E)^{-1/2},
 \qquad z\in\DD.
\end{equation}

Note that the porosity condition of $E$ in \eqref{EQ:POROUS} implies that
$\log\dist(\zeta,E)$ has bounded mean oscillation on $\T$, hence by the
John--Nirenberg inequality there is $0<\varepsilon<1$ and a constant $C(E)>0$, such that for any arc $I\subseteq \T$
\begin{equation}\label{JN}
 \int_I\frac{dm(\zeta)}{\dist(\zeta,E)^{\varepsilon}}\leq C(E) |I|^{1-\varepsilon}.
\end{equation}
Now if $Q(I)$ denotes the Carleson square over $I$, then since $\dist((1-t)\zeta,E)\gtrsim t+\dist(\zeta,E)$, integrating in polar coordinates and using \eqref{JN}, we get
\begin{equation}\label{area}
 \int_{Q(I)}\frac{dA(\lambda)}{\dist(\lambda,E)^{1+\varepsilon}}
 \lesssim\int_I\int_0^{|I|}\frac{dt\,dm(\zeta)}{(t+\dist(\zeta,E))^{1+\varepsilon}}
 \lesssim\int_I\frac{dm(\zeta)}{\dist(\zeta,E)^{\varepsilon}}
 \lesssim|I|^{1-\varepsilon} .
\end{equation}
In particular, $\dist(z,E)^{-1}\in L^1(\DD,dA)$, hence $G_E\in\D$ in view of \textbf{(ii)}.

\begin{proof}[Proof of Theorem~\ref{porous}]
The inclusion $[f]\subseteq\D_E$ always holds, see \cite[Theorem~9.2.3]{Primer}. For the converse, since $|G_E^2|\asymp\delta_E$ on $\T$, a theorem of El-Fallah, Kellay and Ransford \cite[Theorem~3.1]{EKR} implies that $G_E^2\in[f]$, and since $[G_E]=[G_E^2]$ by the theorem of Richter and Sundberg \cite[Theorem~4.3]{RS92}, it suffices to show that $\D_E\subseteq[G_E]$. Moreover, by another theorem of Richter and Sundberg \cite{RS92}, the $M_z$-invariant subspace $\D_E$ is generated by a multiplier of $\D$, hence bounded functions are dense in $\D_E$. Therefore, it suffices to show that every non-zero bounded $g\in\D_E$ belongs to $[G_E]$.

\emph{Outline of the rest of the proof.} The idea is to construct functions $F_n\in[G_E]$ with $F_n\to g$ in $\D$. The Fejér means of $g$ converge to $g$ in $\D$, but they do not vanish near $E$, let alone are dominated by $G_E$. To rectify this, we proceed in two steps.
\begin{enumerate}
    \item[(1)] We cut off the Fejér means near $E$, using equilibrium potentials of sets of small capacity, to Lipschitz functions $u_n$ which still tend to $g$ in $W^{1,2}(\DD)$, but now vanish near $E$, hence are dominated by $G_E$.
    \item[(2)] We upgrade $u_n$ to analytic functions $F_n$ by solving a $\bar\partial$-problem which preserves the domination by $G_E$, so that $F_n\in[G_E]$. Porosity ensures that $F_n$ remains close to $u_n$, so that also $F_n\to g$ in $\D$.
\end{enumerate}

\emph{Step 1. Cutting off near $E$.}
Let $g_n$ denote the Fejér means of $g$, so that $g_n\to g$ in $\D$ and $|g_n|\le\|g\|_\infty$ on $\overline\DD$, and pick numbers $0<\delta_n<1$ with $\delta_n\to0$ and $\delta_n^{-1}\|g_n-g\|_{\D}\to0$. Consider the sets
\[
 E_n=\{\zeta\in E:|g_n(\zeta)|\ge\delta_n\}.
\]
Since $g$ vanishes on $E$, the capacitary weak-type inequality \cite[Theorem~3.3.1]{Primer} gives $\Cap(E_n)\lesssim\delta_n^{-2}\|g_n-g\|_{\D}^2\to0$, hence $E_n$ can be covered by finite unions $A_n$ of closed arcs with $\Cap(A_n)\to0$. Let $\mu_n$ be the equilibrium measure of $A_n$, and consider the potential
\[
 V_n(z)=\Cap(A_n)\int_\T\log\frac{2}{|z-\xi|}\,d\mu_n(\xi),
\]
normalized as in \cite[Chapter~2]{Primer}. Then $V_n$ is continuous on $\overline\DD$, and
\[
 \textbf{(a)}\ V_n=1\ \text{on } A_n,\quad
 \textbf{(b)}\ V_n\to0\ \text{locally uniformly in } \DD,\quad
 \textbf{(c)}\ \|\nabla V_n\|_2^2\le\Cap(A_n)\to0 .
\]
We now cut off $g_n$ near $E_n$ using $V_n$, and on the rest of $E$, where $|g_n|<\delta_n$, by shrinking $g_n$. That is, we set
\[
 u_n=\max\Bigl(0,\,1-2V_n-\frac{\delta_n}{|g_n|}\Bigr)\,g_n .
\]
Then $u_n$ is Lipschitz and vanishes near $E$ by \textbf{(a)}. Since $|g_n|\le\|g\|_\infty$ and $g\neq0$ almost everywhere, properties \textbf{(b)} and \textbf{(c)} together with dominated convergence show that $u_n\to g$ in $W^{1,2}(\DD)$.

\emph{Step 2. The $\bar\partial$-problem via porosity.} Since $u_n$ are not analytic,
we correct them by solving a $\bar\partial$-problem. Consider the Cauchy transform of an essentially bounded function $h\in L^\infty(\DD)$ by
\[
 \mathcal Kh(z)=\int_{\DD}\frac{h(\lambda)}{z-\lambda}\,dA(\lambda)
\]
which defines a bounded continuous function on $\mathbb C$, and satisfies $\bar\partial\,\mathcal
Kh=h$. We claim that the desired candidate is given by
\[
 F_n(z):=u_n(z)-G_E(z)\,\mathcal K(\bar\partial u_n/G_E)(z)=G_E(z)\Bigl(\frac{u_n}{G_E}(z)-\mathcal K\Bigl(\frac{\bar\partial u_n}{G_E}\Bigr)(z)\Bigr).
\]
By construction, each $F_n$ is analytic in $\DD$. To see that $|F_n| \lesssim_n |G_E|$, we observe that the functions $u_n$ (and $\overline \partial u_n$) vanish in a neighborhood of $E$, outside of which $|G_E|$ is bounded from below, and thus $u_n/G_E$
and $\overline \partial u_n/G_E$ are bounded, which from the second expression gives $|F_n|\lesssim_n|G_E|$ in $\DD$. It remains to show that
$F_n\to g$ in $\D$, since then $F_n\in\D$, and the domination principle \cite{RS91} gives $F_n\in[G_E]$. For this, we shall use the following estimate, to be proved in a moment,
\begin{equation}\label{correction}
 \bigl\|\partial\bigl(G_E\,\mathcal K(h/G_E)\bigr)\bigr\|_{L^2(\DD)}\lesssim\|h\|_{L^2(\DD)} ,
\end{equation}
valid for bounded functions $h$ vanishing near $E$. With this at hand, applying $h=\overline \partial u_n$ and using that $\bar\partial g=0$, we get
\[
 \|F_n'-g'\|_{L^2(\DD)}\le\|\partial(u_n-g)\|_{L^2(\DD)}+C\|\bar\partial(u_n-g)\|_{L^2(\DD)}\to0 .
\]
Moreover, by Fubini's theorem, \eqref{dynkin} and \eqref{area}, we have
\[
 \|F_n-u_n\|_{L^1(\DD)}\lesssim\|\bar\partial u_n/G_E\|_{L^1(\DD)}\le\|\bar\partial(u_n-g)\|_{L^2(\DD)}\,\|1/G_E\|_{L^2(\DD)}\to0,
\]
so $F_n(0)\to g(0)$ by the mean-value property. Hence $F_n\to g$ in $\D$, and we conclude that $g\in[G_E]$.
\end{proof}

\begin{proof}[Proof of \eqref{correction}]
Note that by setting $h$ to be zero outside $\DD$, the operator $\partial\,\mathcal K$ is the
restriction to $\DD$ of the classical Beurling--Ahlfors transform, which is an isometry of
$L^2(\mathbb C)$. Therefore, it suffices to show that the operator
$Th=\partial(G_E\,\mathcal K(h/G_E))-\partial\,\mathcal Kh$ is bounded on
$L^2(\DD)$. First, we note that differentiating under the integral sign, one readily verifies that $T$ is an integral operator with kernel given by
\[
 k(z,\lambda):=\frac{G_E'(z)}{G_E(\lambda)(z-\lambda)}-\frac{G_E(z)-G_E(\lambda)}{G_E(\lambda)(z-\lambda)^2}, \qquad z,\lambda \in \DD.
\]
Separating the cases $|z-\lambda|<\dist(z,E)/2$ and $|z-\lambda|\ge\dist(z,E)/2$, it is
a simple exercise using \eqref{dynkin} to show that kernel is dominated by
\[
 |k(z,\lambda)|\lesssim k_0(z,\lambda)=\frac1{\dist(z,E)^{1/2}\,|z-\lambda|\,\dist(\lambda,E)^{1/2}},
\]
where $k_0$ is now a symmetric kernel. Now invoking the classical Schur test, we see that the boundedness of $T$ on
$L^2(\DD)$, simply reduces to verifying the estimate
\[
 \int_{\DD}k_0(z,\lambda)\,\dist(\lambda,E)^{-1/2-\varepsilon}\,dA(\lambda)\lesssim
 \dist(z,E)^{-1/2-\varepsilon},\qquad z\in\DD .
\]
This follows by partitioning $\DD$ into the disk $\{\lambda\in\DD:|z-\lambda|<\dist(z,E)/2\}$ and the family of dyadic annuli
\[
\{\lambda\in \DD: 2^{j-1}\dist(z,E)\le|z-\lambda|<2^{j}\dist(z,E)\}, \qquad j=0,1,2,\dots,
\]
squeezing them inside relevant Carleson squares of side-lengths $\asymp2^j \dist(z,E)$, and applying \eqref{area}. 
\end{proof}

\subsection{Singular capacity and evaporating masses}\label{SEC:HARTZ}

Here we establish Theorem~\ref{distance}. As before, we first gather a few
observations that will principally carry the proof.

\paragraph{Carleson's formula.} Carleson's formula for singular inner functions asserts that for $g\in H^2$
\begin{equation}\label{carleson}
 \|S_\mu g\|_{\D}^2=\|g\|_{\D}^2+2\int_\T|g|^2K_\mu\,dm , \qquad K_\mu(\zeta)=\int_\T \frac{d\mu(\xi)}{|\zeta-\xi|^{2}},
\end{equation}
where both sides may be infinite, see for instance \cite[Chapter~7]{Primer}. In particular, for a function $g\in \D$, we have that $S_\mu g\in\D$ if and only if $\int_\T|g|^2K_\mu\,dm<\infty$.

\paragraph{An atomic measure on $E$.} Note that $E$ has finite
Beurling--Carleson entropy, since $\log|f|$ is integrable on $\T$ and
$|f|\lesssim\delta_E^\alpha$ by \eqref{holder}. Let $a_I,b_I$ denote the
endpoints of a complementary arc $I$ of $E$, and consider
\[
 \nu=\sum_I w(I)\,\bigl(\delta_{a_I}+\delta_{b_I}\bigr),\qquad
 w(I)=\int_I\Bigl(1+\log\frac1{\delta_E(\zeta)}\Bigr)dm(\zeta),
\]
which defines a finite Borel measure on $E$, since
$\nu(\T)=2\int_\T(1+\log(1/\delta_E))\,dm<\infty$ by the Beurling--Carleson
condition on $E$. The main step in the proof is the following lemma.

\begin{lemma}\label{key}
If $g\in\D$ and $\int_\T|g|^2K_\nu\,dm<\infty$, then $g\in[f]$.
\end{lemma}

\begin{proof}
The idea is to approximate $g$ by $F_ng$, where
$F_n\in[f]$ are outer functions with $|F_n|=1$ on $\T$ away from a small
neighbourhood of $E$. For $n\ge1$, let $F_n$ be the outer function with
\[
 |F_n|=\chi_n=\min(1,n\delta_E)\qquad\text{on }\T .
\]
Indeed, the Beurling--Carleson condition on $E$ ensures that this is well-defined.
Then $F_n\to1$ pointwise in $\DD$. Recall the local Dirichlet integral
\[
 \D_\xi(u)=\int_\T\frac{|u(\zeta)-u(\xi)|^2}{|\zeta-\xi|^{2}}\,dm(\zeta),
 \qquad \D(u)=\int_\T\D_\xi(u)\,dm(\xi),
\]
see \cite[Chapter~7]{Primer}. Since $|F_n|\le1$, splitting
$F_n(\zeta)h(\zeta)-F_n(\xi)h(\xi)$ in the obvious way gives
\[
 \D(F_nh)\le2\,\D(h)+2\int_\T|h(\xi)|^2\,\D_\xi(F_n)\,dm(\xi),\qquad h\in\D .
\]
We shall show that
\[
\textbf{(i)} \quad \D_\xi(F_n)\lesssim_n1, \qquad \textbf{(ii)} \quad \D_\xi(F_n)\lesssim K_\nu(\xi),
\]
where the constant in \textbf{(ii)} is independent of $n$. Taking these for granted, \textbf{(i)} shows that $F_n$ is a multiplier of $\D$. In particular $F_n\in\D$, so $F_n\in[f]$ by \cite[Theorem~3.1]{EKR}, and approximating $g$ by polynomials gives $F_ng\in[f]$. By \textbf{(ii)}, the functions
$F_ng$ are bounded in $\D$, and since they converge to $g$ pointwise in $\DD$,
they converge weakly, so $g\in[f]$.

To prove \textbf{(i)} and \textbf{(ii)}, we use the formula of Richter and Sundberg for the local
Dirichlet integral of an outer function \cite{RS91}, together with the
elementary inequality $x^2-y^2-2y^2\log(x/y)\lesssim(x-y)^2(1+\log(1/x))$ for
$0<x,y\le1$. Since $\chi_n\ge\min(1,\delta_E)$, this gives
\[
 \D_\xi(F_n)\lesssim\int_\T\frac{|\chi_n(\zeta)-\chi_n(\xi)|^2}{|\zeta-\xi|^2}
 \Bigl(1+\log\frac1{\delta_E(\zeta)}\Bigr)dm(\zeta) .
\]
Since $\chi_n$ is Lipschitz, the difference quotient is bounded, which gives \textbf{(i)}. For \textbf{(ii)}, note that $|\chi_n(\zeta)-\chi_n(\xi)|\le\min(1,|\zeta-\xi|/\delta_E(\zeta))$, since $t\mapsto\min(1,nt)$ is non-decreasing while $t\mapsto\min(1,nt)/t$ is non-increasing. If $\zeta$ lies in a complementary arc $I$ with nearer endpoint $a$, then $\delta_E(\zeta)\asymp|\zeta-a|$, so the difference quotient is $\lesssim\min(|\zeta-\xi|^{-1},|\zeta-a|^{-1})\lesssim|\xi-a|^{-1}$. Integrating over each $I$ and summing, we arrive at
\[
 \D_\xi(F_n)\lesssim\sum_I w(I)\Bigl(\frac1{|\xi-a_I|^2}+\frac1{|\xi-b_I|^2}\Bigr)=K_\nu(\xi). \qedhere
\]
\end{proof}

\begin{proof}[Proof of Theorem~\ref{distance}]
Since $[f]=[F_E]$ by the proof of Theorem~\ref{set}, we may assume that
$|f|=\delta_E$ on $\T$.

\emph{The lower bound.} This argument is due to Hartz. Fix a polynomial $p$ and a positive measure $\mu$ on $E$.
Since $|f|=\delta_E(\zeta)\le|\zeta-\xi|$ for $\xi\in E$, we get
$\int_\T|pf|^2K_\mu\,dm\leq \|p\|_{L^\infty(\T)}^2\,\mu(\T)$. Hence $S_\mu pf\in\M_\mu$ by \eqref{carleson}, and
expanding the norms using $\langle h,1\rangle_{\D}=h(0)$ and
$S_\mu(0)=e^{-\mu(\T)}$, the formula \eqref{carleson} gives
\[
 \dist_{\D}(1,\M_\mu)^2\leq\|1-S_\mu pf\|_{\D}^2\le\|1-pf\|_{\D}^2
 +2\bigl(1-e^{-\mu(\T)}\bigr)|pf(0)|+2\|p\|_{L^\infty(\T)}^2\,\mu(\T) .
\]
Taking the supremum over all such $\mu$ with $\mu(\T)\le\varepsilon$, letting
$\varepsilon\to0$, and then taking the infimum over $p$, we conclude that
$\Sc(E)\le\dist_{\D}(1,[f])$.

\emph{The upper bound.} The idea is to show that $\M_{t\nu}\subseteq[f]$ for
all $t>0$. If that holds, then
\[
\dist_{\D}(1,[f])\le\dist_{\D}(1,\M_{t\nu}), \qquad t>0,
\]
and since the mass of $t\nu$ evaporates as $t\to0$, we get
$\dist_{\D}(1,[f])\le\Sc(E)$. To this end, let $g\in\M_{t\nu}$, that is,
$g=S_{t\nu}u\in\D$ for some $u\in H^2$. By Carleson's formula \eqref{carleson}
applied to $\mu=t\nu$, we have $\int_\T|u|^2K_\nu\,dm<\infty$, and since $|g|=|u|$ on $\T$, the function $g$ itself satisfies the assumptions
of Lemma~\ref{key}. Hence $g\in[f]$, and thus $\M_{t\nu}\subseteq[f]$.
\end{proof}

\end{document}